\documentclass[11pt]{amsart}
\usepackage[T1]{fontenc}
\usepackage{lmodern}
\usepackage{amsmath,amssymb,amsthm,mathtools}
\usepackage[margin=1in]{geometry}
\usepackage{microtype,enumitem}
\usepackage{tikz,placeins}
\usepackage[colorlinks=true,linkcolor=blue,citecolor=blue,urlcolor=blue]{hyperref}
\hypersetup{
  pdftitle={Automatic Tubular Groups},
  pdfauthor={Daniel T. Wise}
}
\setlist[enumerate]{itemsep=3pt,topsep=5pt}
\newtheorem{theorem}{Theorem}
\newtheorem{proposition}[theorem]{Proposition}
\newtheorem{lemma}[theorem]{Lemma}
\newtheorem{corollary}[theorem]{Corollary}

\newcommand{\Z}{\mathbb Z}
\newcommand{\R}{\mathbb R}
\newcommand{\Q}{\mathbb Q}
\newcommand{\conv}{\operatorname{conv}}
\newcommand{\CAT}{\operatorname{CAT}(0)}
\newcommand{\idle}{\mathtt{\iota}}
\newcommand{\src}{\operatorname{src}}
\newcommand{\tgt}{\operatorname{tgt}}

\title[Automatic Tubular Groups]{Automatic Tubular Groups}
\author[D.~T.~Wise]{Daniel T. Wise}
\address{Dept. of Mathematics\\
Weizmann Institute of Science}
\email{daniel.wise@weizmann.ac.il}
\date{1 December 2026}
\begin{document}
\begin{abstract}
We give a proof of automaticity for an unfortunate tubular group
claimed to be automatic by Wise thirty years ago.
The argument extends to groups splitting as finite graphs of finitely
generated free abelian groups with infinite cyclic edge groups, provided
the vertex spaces admit strictly convex norms assigning equal lengths to
the two images of each edge generator. In particular, every CAT(0)
tubular group is automatic. For tubular groups, the norm condition
is decidable by rational linear programming.
\end{abstract}
\maketitle

\section*{Introduction}

We prove that the group
$$
 W=\langle a,b,s,t\mid [a,b]=1,\ s^{-1}as=(ab)^2,\
 t^{-1}bt=(ab)^2\rangle
$$
is automatic (Theorem~\ref{thm:model}).
In \cite{WiseNonHopf} we introduced $W$ as a non-Hopfian CAT(0)
group, but the automaticity argument given there was incorrect
\cite[ex~1.5]{WiseCubular}.
Its automaticity has been a longstanding open problem
\cite{Elder}\cite[ques~36]{McCammond}.

The construction extends to groups splitting as finite graphs
of finitely generated free abelian groups with infinite cyclic edge groups.
Norms on the real vertex spaces are \emph{compatible} if the two
images of each edge generator have equal length. Compatible strictly
convex norms imply automaticity (Theorem~\ref{thm:norms}).
When every vertex group is $\Z^2$, the group is called \emph{tubular}.
In particular, every CAT(0) tubular group is automatic
(Corollary~\ref{cor:cat}).

For tubular groups, we also show that the norm condition is equivalent
to admitting a metrically proper action on a CAT(0) cube complex,
and give a finite linear test for these conditions
(Theorem~\ref{thm:criteria} and Corollary~\ref{cor:decidable}).
The non-Hopfian one-relator groups studied by Button \cite{Button}
and Gardam--Woodhouse \cite{GardamWoodhouse} are also automatic
(Corollary~\ref{cor:one-relator}).

\section{The motivating case}\label{sec:wise}

\begin{theorem}\label{thm:model}
The group $W$ is automatic.
\end{theorem}

An \emph{automatic structure with uniqueness} is a regular language
over a finite generating alphabet, with exactly one word for each
group element, whose paths for $g$ and $gx$ \emph{synchronously
$K$-fellow travel}: they remain within distance $K$ at equal reading
times, for a constant $K$ independent of $g$ and the generator $x$.
The paths start at $1$ in the Cayley graph and wait at their endpoints
after their words end
\cite[thm~2.3.5]{WP}.
Let $d=(ab)^2$ and use the alphabet
$$
 \Sigma=\{a,b,d,s,t\}^{\pm1}\cup\{\idle\},
$$
where $\idle$ represents $1$ \cite[def~2.1.1]{WP}.
Each symbol takes one step and contributes one to the word length $|w|$.

\subsection{Normal forms and carries}

Use additive notation inside vertex groups. Identify
$V=\langle a,b\rangle$ with $\Z^2$, writing
$$
 a=(1,0),\qquad b=(0,1),\qquad d=(2,2),\qquad \mathcal D=\{a,b,d\}.
$$
For a stable letter $y$, use the source and target directions
$$
\begin{array}{c|rrrr}
y&s&t&s^{-1}&t^{-1}\\\hline
\src(y)&a&b&d&d\\
\tgt(y)&d&d&a&b
\end{array}
\qquad
y\,\tgt(y)^k=\src(y)^k y.
$$
Choose a transversal $S_e$ for $V/\Z e$, containing $0$. The
HNN normal form is
\begin{equation}\label{eq:wise-nf}
 v_0y_1z_1\cdots y_mz_m,
 \qquad v_0\in V,\quad z_i\in S_{\tgt(y_i)},
\end{equation}
with $z_i\ne0$ when $y_{i+1}=y_i^{-1}$. These tuples are unique
\cite{Serre}. We call $v_0$ the \emph{head}, $z_m$ the \emph{terminal
block} when $m>0$, and the remaining $z_i$ the \emph{internal blocks}.

Right multiplication changes the last block first. At an internal
block, let $e=\tgt(y_i)$ and $f=\src(y_{i+1})$. A correction from
the right adds $nf$. Write
$$
 z_i+nf=ke+z_i',\qquad z_i'\in S_e.
$$
Move $ke$ to the left across $y_i$ and continue. The integer $k$ is
the \emph{carry}.

\paragraph{The timing problem.}
For $n\ge1$, the relation $sd=as$ gives
\begin{equation}\label{eq:wise-example}
 (sa^2b)^n a=a(sab^{-1})^n.
\end{equation}
The words $(sa^2b)^n$ and $a(sab^{-1})^n$ represent adjacent
elements and have lengths $4n$ and $3n+1$. Moving the final $a$
to the left changes the length of every block by one.

\subsection{Four residues in each strip}

The vectors $\pm a,\pm b,\pm d$ are the vertices of a hexagon.
To bound the carries, choose the following supporting functionals
$\ell_e$ and primitive kernel vectors $p_e$:
$$
\begin{array}{c|c|c}
e&\ell_e(x,y)&p_e\\\hline
a&4x-3y&(3,4)\\
b&4y-3x&(4,3)\\
d&x+y&(1,-1)
\end{array}
$$
They satisfy $\ell_e(e)=4$ and $|\ell_e(f)|<4$ for $f\ne e$ in
$\mathcal D$. Let
$$
 S_e=\{z\in\Z^2:0\le\ell_e(z)<4\},\qquad
 m_e(v)=\left\lfloor\frac{\ell_e(v)}4\right\rfloor,
 \qquad \sigma_e(v)=v-m_e(v)e.
$$
Since $m_e(v+ke)=m_e(v)+k$, $S_e$ is a transversal for $\Z e$.
For $z\in S_e$ and $x\in\pm\mathcal D$,
\begin{equation}\label{eq:wise-unit}
 z+x=ke+z',\qquad z'=\sigma_e(z+x),\qquad k\in\{-1,0,1\}.
\end{equation}

The strip has four residue classes, given by $\ell_e(z)=\rho$ for
$0\le\rho<4$. Each is a translate of $\Z p_e$. Choose origins
$$
 r_{a,\rho}=r_{b,\rho}=\rho(a+b),\qquad
 (r_{d,0},r_{d,1},r_{d,2},r_{d,3})=(0,a,a+b,2a+b).
$$
Each strip point is uniquely $np_e+r_{e,\rho}$, with $n\in\Z$.
For $v=(x,y)$ let $A(v)=a^xb^y$, using signed powers. Let
$P_e=A(p_e)$ and spell a strip point by the \emph{raw word}
\begin{equation}\label{eq:wise-raw}
 B_e(np_e+r_{e,\rho})=P_e^{[n]}A(r_{e,\rho}),
\end{equation}
where $P^{[n]}=P^n$ for $n\ge0$ and $(P^{-1})^{-n}$ for $n<0$.
These languages are regular and
$B_e(0)$ is empty.

\subsection{Equal lengths by bounded padding}

Fix $e,f\in\mathcal D$. On $S_e$, join $z$ to $\sigma_e(z+f)$
whenever the carry is nonzero. Negative $f$-moves traverse the same
edges in reverse. Let $\mathcal C_{e,f}(z)$ be the component containing $z$.

For $e\ne f$, the moves with nonzero carry have the following
residue chains:
$$
\begin{array}{c|l}
\ell_e(f)&\text{nontrivial residue chains}\\\hline
-3&0\longrightarrow1\longrightarrow2\longrightarrow3\\
2&2\longrightarrow0,\quad3\longrightarrow1\\
1&3\longrightarrow0
\end{array}
$$
Unlisted residues are isolated. Each residue chain lifts uniquely
through a given strip point, so every component has at most four points.
For $e=f$, the section point is unchanged and the components are
singletons.

Let
\begin{equation}\label{eq:wise-padding}
 L_{e,f}(z)=\max_{w\in \mathcal C_{e,f}(z)}|B_e(w)|,
 \qquad
 B_{e,f}(z)=B_e(z)\idle^{\,L_{e,f}(z)-|B_e(z)|}.
\end{equation}
Thus a continuing unit carry preserves the spelled block length.

\paragraph{The normal words.}
Spell the head $v_0$ by $A(v_0)$, every internal block $z_i$ by
$B_{\tgt(y_i),\src(y_{i+1})}(z_i)$, and the terminal block by its
raw word. Let $L$ be the resulting language. It has unique
representatives by \eqref{eq:wise-nf}.

In \eqref{eq:wise-example}, the relevant component is
$\mathcal C_{d,a}(2a+b)=\{2a+b,a-b\}$, since
$(2a+b)+a=d+(a-b)$. Its raw words are $a^2b$ and $ab^{-1}$,
of lengths $3$ and $2$. The second receives one pause whenever
it is an internal block. The two normal words are therefore
$$
 (sa^2b)^n,\qquad a(sab^{-1}\idle)^{n-1}sab^{-1},
$$
both of length $4n$.

\paragraph{Local comparison and bounded padding.}
If $z,z'\in S_e$ differ by an element of a fixed finite set, their
period exponents differ by a bounded amount. Common signed period
copies give a common prefix, followed by bounded tails. If the signs
are opposite, both powers are bounded. Consequently their raw words
have uniformly bounded length difference and synchronously fellow
travel. The same is true with starting points differing by a fixed
finite set of vertex elements: commutativity preserves that difference
along the common prefix. Component differences lie in a fixed finite
set. Their raw length differences, and therefore the
padding in \eqref{eq:wise-padding}, are uniformly bounded. Appending
these bounded pauses preserves local fellow travelling.

\paragraph{Regularity.}
Translation by $p_e$ preserves the graph. Translating the
finite component of $r_{e,\rho}$ by $np_e$ adds $n$ to each period
exponent, leaving the residue words fixed. For sufficiently positive
or sufficiently negative $n$, all these exponents have the same sign.
Increasing $n$ by one then changes every raw length by the same amount.
The padding is therefore constant on each tail, with only finitely
many remaining cases. Thus the padded block languages are regular.

The language $L$ is regular: a finite
automaton records the incoming stable letter, guesses and checks the
next one, and reads the corresponding regular block language. At an
inverse pair it excludes the single word spelling $0$.

\subsection{Synchronous fellow travelling}

\begin{lemma}[Bounded delay]\label{lem:timing}
Suppose two word paths are divided into the same number $m\ge1$ of
factors, possibly empty. Suppose corresponding factor paths synchronously
$K$-fellow travel at their actual starting points, including time $0$,
with the shorter factor resting at its endpoint.
If the sum of the absolute differences of their factor lengths is at
most $D$, the complete paths synchronously $(K+D)$-fellow travel.
\end{lemma}
\begin{proof}
Compare a position to the same local time in the corresponding
factor, capped at its endpoint. The global times differ by at most
the sum of the preceding length differences and the current one,
hence by at most $D$. Moving along the other path to the original
time costs at most $D$. Use the same argument with the paths
interchanged if one has already ended.
\end{proof}

\paragraph{Vertex multipliers.}
Multiply by $x\in\pm\mathcal D$. For $m>0$, let $u_m=x$ and
$e_i=\tgt(y_i)$, and normalize from right to left:
\begin{equation}\label{eq:wise-normalize}
 k_i=m_{e_i}(z_i+u_i),\qquad
 z_i'=z_i+u_i-k_ie_i,\qquad
 u_{i-1}=k_i\src(y_i).
\end{equation}
Replace the head by $v_0+u_0$. All carries are $0$ or $\pm1$.
Between inverse stable letters the two incident directions coincide,
so the section representative is unchanged and no new cancellation
occurs. Once a carry vanishes, all earlier blocks are unchanged.

If $i<m$ and $k_i\ne0$, the corresponding padded block lengths agree.
Only the terminal block and the block where
the carry stops can change length. If it reaches the head, the head
replaces that second block. Each change is bounded by local
comparison. Thus the sum of the absolute factor-length changes is
uniformly bounded.

Let $b_i,b_i'$ be the prefix values immediately after $y_i$.
The normalization equations give
\begin{equation}\label{eq:wise-prefix}
 b_i'=b_i(k_ie_i),\qquad b_i'z_i'=b_iz_i u_i.
\end{equation}
Consequently corresponding block starts lie in one left coset of
$V$ and differ by a signed attachment or $0$. Also,
$z_i'-z_i=u_i-k_ie_i$ ranges over a finite set. Local comparison
applies uniformly to the padded blocks. The head words also fellow
travel, since their two exponents change by bounded amounts. The
stable-letter factors have length one and bounded starting displacements.
Lemma~\ref{lem:timing} proves synchronous
fellow travelling. For $m=0$, only the head comparison is needed.

\paragraph{Stable-letter multipliers.}
Appending $y\in\{s,t\}^{\pm1}$ adds $y$ and a zero terminal block,
unless the last stable letter is $y^{-1}$ and its terminal block is
zero, in which case they cancel. Only the last surviving block can
gain or lose bounded padding. Its raw word stays fixed, so the new normal
word differs by a bounded suffix. This proves
Theorem~\ref{thm:model}.

\begin{corollary}\label{cor:non-hopfian}
Automatic groups need not be Hopfian.
\end{corollary}
\begin{proof}
Let $h=ab$ and $d=h^2$. The assignments
$$
 \phi(a)=a^2,\qquad \phi(b)=b^2,\qquad
 \phi(s)=s,\qquad \phi(t)=t
$$
define an endomorphism of $W$. Its image contains $d=a^2b^2$, hence
$a=sds^{-1}$ and $b=tdt^{-1}$, so $\phi$ is surjective.
The element $[shs^{-1},tht^{-1}]$ is nontrivial by Britton's lemma:
its expanded word is reduced because $h\notin\langle d\rangle$.
Its image is $[a,b]=1$, so $\phi$ is not injective.
\end{proof}

\section{Compatible norms and integer weights}\label{sec:norms}

Let $G$ split as a finite graph $\Gamma$ of groups with
vertex groups $H_v\cong\Z^{r_v}$, $r_v\ge1$, and
infinite cyclic edge groups. For an oriented edge $e$, let $o(e)$ and
$t(e)$ be its initial and terminal vertices, and let $\bar e$ be its
reverse. Choose one
generator for each unoriented edge group. Its images are the
\emph{attachment vectors}
$$
 a_e\in H_{o(e)}-\{0\},\qquad
 a_{\bar e}\in H_{t(e)}-\{0\}.
$$
Norms $N_v$ on $H_v\otimes\R$ are
\emph{compatible} when
$N_{o(e)}(a_e)=N_{t(e)}(a_{\bar e})$ for every edge.

\begin{theorem}[Automaticity]\label{thm:norms}
If the vertex spaces admit compatible strictly convex norms, then
$G$ is automatic.
\end{theorem}

\begin{corollary}\label{cor:cat}
Every CAT(0) group admitting such a splitting is
automatic. More generally, such a group is automatic if it acts
properly by semisimple isometries on a complete
CAT(0) space.
\end{corollary}
\begin{proof}
The flat torus theorem \cite[thm~II.7.1]{BH} gives Euclidean
translation norms on the vertex lattices. The two images of an edge
generator are conjugate, so their translation lengths agree.
\end{proof}

\paragraph{Relation to combination theorems.}
Baumslag--Gersten--Shapiro--Short prove automaticity for amalgams of
two finitely generated abelian groups \cite[thm~B]{BGSS}.
Shapiro develops related combination results for graphs of groups
\cite{Shapiro}. Hermiller--Holt--Rees--Susse give combination theorems
using coset automaticity \cite{HHRS}. Applied to the raw strip languages above, their results
give asynchronous automaticity for $W$
\cite[thms~A and 2.2]{HHRS}. Their synchronous criterion requires
geodesic subgroup--coset factorizations
\cite[thm~B, hyp~(ii)]{HHRS}. For the displayed splitting of $W$,
this hypothesis cannot hold for all three edge subgroups with any
common finite vertex generating set $X$.

Indeed, fix one of these cyclic subgroups $H\le V$ and let
$Q=\conv(X^{\pm1})$. Strong coset fellow travelling bounds the
distance between representatives of the same coset. If $u$ is a
vertex of $Q$ outside $H\otimes\R$, every geodesic for $nu$, $n\ge1$, uses
only letters with value $u$. The required geodesic factorization
therefore puts representatives of every $nu$ in the coset language.
Two distinct vertices on the same side of $H\otimes\R$ have
positive multiples in the same $H$-coset. Scaling these multiples
contradicts the bounded displacement. Thus $Q$ must be a parallelogram
with a pair of vertices on $H\otimes\R$, which is impossible for
all three slopes $a,b,d$.

The single-amalgam argument in \cite[prop~6.4]{HHRS} uses the same
bounded-decrease principle as our synchronization argument.

\begin{proposition}\label{prop:equiv}
Compatible strictly convex norms exist if and only if the following
\emph{power condition} holds: there are positive integers
$n_e=n_{\bar e}$ such that every element of
$$
 \mathcal E_v=\{\pm n_ea_e:o(e)=v\}
$$
is a vertex of $\conv(\mathcal E_v)$, at every vertex $v$.
\end{proposition}
\begin{proof}
Given norms, let $x_e^*=1/N_{o(e)}(a_e)=x_{\bar e}^*$.
The distinct signed vectors $x_e^*a_e$ lie on a strictly convex unit
sphere, so each is strictly exposed in this finite set. Preserve
coincidences of parallel vectors by imposing
$|q|x_e=x_f$ whenever incident attachments satisfy $a_e=qa_f$.
Together with $x_e=x_{\bar e}$, these are rational linear equations.
Choose a positive rational solution close to $x^*$ in their solution
space. The strict supporting inequalities persist. Clearing a common
denominator gives the weights $n_e$.

Conversely, for $\mathcal E_v\ne\varnothing$, choose representatives
$u_i$ modulo sign and functionals $\lambda_i$ with
$\lambda_i(u_i)=1$ and $|\lambda_i(u_j)|<1$ for $j\ne i$.
Fix a Euclidean norm and, for sufficiently small $\varepsilon_i>0$,
let
$$
 q_i(x)=\lambda_i(x)^2+
 \varepsilon_i\|x-\lambda_i(x)u_i\|_2^2,
 \qquad N(x)=\max_i\sqrt{q_i(x)}.
$$
Each $q_i$ is positive definite, $q_i(u_i)=1$, and $q_i(u_j)<1$
for $j\ne i$. The intersection of these finitely many ellipsoids is
strictly convex, so $N$ is a strictly convex norm with $N(u_i)=1$.
Let $N_v=N$. Then $N_v(a_e)=1/n_e$, so the norms are compatible.
For an empty incident set choose any Euclidean norm.
\end{proof}

\section{Automatic normal forms for exposed attachments}\label{sec:strips}

Allow vertex groups $A_v=\Z^{r_v}\oplus F_v$, with $F_v$ finite
abelian. Choose a basis of each free factor, and let $X_v$ consist
of its signed basis elements and the nonzero elements of $F_v$.

Let $E_e=(u_e,\eta_e)\in A_{o(e)}$ be the image of the chosen
edge generator, with $u_e\ne0$.

\begin{proposition}\label{prop:exposed}
Suppose every signed free attachment vector at every vertex is a vertex
of their convex hull. Then $\pi_1\Gamma$ has an automatic language
of reduced graph-of-groups normal forms. Its edge traversals project
to geodesics in the Bass--Serre tree, and its vertex words stay at the
corresponding tree vertices.
\end{proposition}

\subsection{Fixed coordinates and raw words}

For each free attachment vector $u$, choose a primitive integral
functional $\ell$ such that
\begin{equation}\label{eq:support}
 M=\ell(u)>0,\qquad |\ell(f)|<M\quad(f\ne\pm u),
\end{equation}
where $f$ ranges over the other signed free attachments at that
vertex. Strict separation and rational approximation supply $\ell$.
Extend $\ell$ to $A_v$ by $\ell(h,\alpha)=\ell(h)$.
For $E=(u,\eta)$ let
$$
 S_E=\{(h,\alpha):0\le\ell(h)<M\},\qquad
 m_E(z)=\left\lfloor\frac{\ell(z)}M\right\rfloor,
 \qquad \sigma_E(z)=z-m_E(z)E.
$$
Since $m_E(z+kE)=m_E(z)+k$, the set $S_E$ is a transversal for
$\langle E\rangle$, with projection $\sigma_E$.

Choose a basis $p_1,\ldots,p_{r_v-1}$ of
$\ker\ell\cap\Z^{r_v}$ and one $q_\rho$ with $\ell(q_\rho)=\rho$
for each $0\le\rho<M$, with $q_0=0$. Every strip element is uniquely
\begin{equation}\label{eq:raw-coordinates}
 z=\sum_j n_jp_j+Q_\lambda,
 \qquad Q_\lambda=(q_\rho,\alpha),\quad \lambda=(\rho,\alpha).
\end{equation}
Choose fixed words $P_j$ and $R_\lambda$ over $X_v$ for these elements,
with $R_{(0,0)}$ empty, and use the raw spelling
$$
 B_E(z)=P_1^{[n_1]}\cdots P_{r_v-1}^{[n_{r_v-1}]}R_\lambda.
$$

The raw language is regular. For any fixed finite set of differences
$z'-z$, every $n_j'-n_j$ is bounded. Comparing the ordered power
runs gives a bounded total length discrepancy and uniform fellow
travelling within corresponding runs. Lemma~\ref{lem:timing} gives
local synchronous fellow travelling. A bounded displacement of the
starting point is also allowed, since the vertex group is abelian.

\subsection{Padding and the carry estimate}

\begin{lemma}\label{lem:padding}
For each next attachment $U=(f,\varphi)$, bounded padding turns
$B_E(z)$ into a regular language of words $B_{E,U}(z)$, of lengths
$L_{E,U}(z)$, such that
\begin{equation}\label{eq:carry}
 z+nU=kE+z',\quad z,z'\in S_E
 \quad\Longrightarrow\quad
 |k|\le|n|,\qquad
 |L_{E,U}(z')-L_{E,U}(z)|\le C(|n|-|k|).
\end{equation}
The constant is uniform over $E$ and $U$. The padded
words retain the local comparison property of the raw words.
\end{lemma}
\begin{proof}
Join $z$ to $\sigma_E(z+U)$ when the unit carry is nonzero.
Let $\mathcal C(z)$ be the component containing $z$.
Negative unit moves reverse the same edges. Let $s=\ell(f)$.
If $0<|s|<M$, adding $U$ with nonzero carry changes the residue by
$s-M\operatorname{sign}(s)$. Thus a component is a path, and a
chain of $N$ edges satisfies
$$
 N(M-|s|)<M.
$$
If $s=0$, there are no edges. If $s=\pm M$, the support condition
forces $f=\pm u$. A move changes only the finite coordinate, by
$\varphi\mp\eta$. The components are then finite cycles, possibly
singletons. In every case the components $\mathcal C(z)$ are uniformly finite,
and their points differ by a fixed finite set of vertex elements.

As in \eqref{eq:wise-padding}, let
\begin{equation}\label{eq:general-padding}
 L_{E,U}(z)=\max_{w\in\mathcal C(z)}|B_E(w)|,
 \quad B_{E,U}(z)=B_E(z)\idle^{\,L_{E,U}(z)-|B_E(z)|}.
\end{equation}
Local comparison proves boundedness of the padding and preserves
local fellow travelling. Nonzero unit-carry steps preserve $L_{E,U}$.

For regularity, translation by each $p_i$ preserves the graph.
Let the points in the component of a fixed $Q_\lambda$ be
$Q_{\lambda_j}+\sum_i k_{ji}p_i$. If $w_i=|P_i|$ and
$c_\lambda=|R_\lambda|$, the padding at
$\sum_i n_ip_i+Q_\lambda$ is
$$
 \max_j\left(\sum_i w_i|n_i+k_{ji}|+c_{\lambda_j}\right)
 -\sum_iw_i|n_i|-c_\lambda.
$$
For each coordinate, partition $\Z$ into two tails and the individual
points of a sufficiently large central interval. The displayed function
is constant on each product of these pieces. There are finitely many
such products, and each gives a regular ordered-power language with a
fixed suffix.

Finally perform $|n|$ additions of $\operatorname{sign}(n)U$,
normalizing after each one. All nonzero unit carries have the same
sign and their sum is $k$. Exactly $|k|$ steps have nonzero carry
and hence preserve the padded length. Each of the remaining
$|n|-|k|$ steps changes it by a bounded amount, by local comparison.
This proves \eqref{eq:carry}.
\end{proof}

\subsection{The global normal forms}

\begin{proof}[Proof of Proposition~\ref{prop:exposed}]
Use graph-of-groups paths, retaining their initial and
terminal vertices. Regard $X_v\cup\{\idle\}$ as vertex letters at $v$,
and $t_e$ as an edge letter from $o(e)$ to $t(e)$. The relations are
$$
 t_{\bar e}=t_e^{-1},\qquad t_e(kE_{\bar e})=(kE_e)t_e.
$$
Let $v_0$ be a base vertex. The normal forms starting there are
\begin{equation}\label{eq:general-nf}
 h_0t_{e_1}r_1\cdots t_{e_m}r_m,
 \qquad h_0\in A_{v_0},\quad r_i\in S_{E_{\bar e_i}},
\end{equation}
where the edges form a path and $r_i\ne0$ if $e_{i+1}=\bar e_i$.
For each terminal vertex, these normal forms are unique by the
graph-of-groups normal-form theorem \cite{Serre}.
Spell the head by ordered basis powers followed by a
fixed finite-coordinate word. Use the raw word for the terminal block
and the padded word for each internal block, as in
\eqref{eq:general-padding} with
$(E,U)=(E_{\bar e_i},E_{e_{i+1}})$. The language is regular for the
same finite-state reason as in the model case.

Choose maximal-tree paths $\gamma_v$ from $v_0$ to $v$.
Give each typed letter $x:v\to w$ the based value
$\gamma_vx\gamma_w^{-1}$, retaining its type label in the finite
symmetric generating alphabet. Each symbol takes one step, including
maximal-tree edges of value $1$. Identify vertex elements with their
based images. A prefix of type $v$ and based value $p$ records the
Bass--Serre vertex $pA_v$.

If $m=0$, multiplying by a vertex generator uses only the head
comparison. For $m>0$, multiplication by a terminal vertex generator
$\xi$ gives an initial carry bounded by a uniform constant $B$. Subsequent
normalization satisfies
$$
 r_i+k_{i+1}E_{e_{i+1}}=k_iE_{\bar e_i}+r_i'.
$$
Let $L_i=L_{E_{\bar e_i},E_{e_{i+1}}}$ for $i<m$.
Lemma~\ref{lem:padding} gives $|k_1|\le\cdots\le|k_m|\le B$ and
\begin{equation}\label{eq:total-delay}
 \sum_{i<m}|L_i(r_i')-L_i(r_i)|
 \le C\sum_{i<m}(|k_{i+1}|-|k_i|)\le CB.
\end{equation}
The head and terminal block have bounded length changes as well.
Between inverse edges the attachments coincide, so the intervening
representative is unchanged and no new cancellation occurs.

Let $b_i,b_i'$ be the prefix values at the start of the $i$th vertex
word. Then $b_i'=b_i(k_iE_{\bar e_i})$. The starting displacements
and the internal differences
$r_i'-r_i=k_{i+1}E_{e_{i+1}}-k_iE_{\bar e_i}$, $i<m$, range over
finite sets, as does the terminal difference
$r_m'-r_m=\xi-k_mE_{\bar e_m}$. Corresponding edge-letter factors
have equal length and bounded starting displacements, so they also
fellow travel uniformly. These comparisons and
\eqref{eq:total-delay} verify the hypotheses of
Lemma~\ref{lem:timing}, giving synchronous fellow travelling.

Appending an edge adds that edge and a zero terminal block, or
cancels a final inverse edge with its zero block. Only the last
surviving block can gain or lose bounded padding, while its raw word
stays fixed.

The sublanguage ending at $v_0$ has one word per group element.
Each based alphabet generator is represented by the fixed typed loop
$\gamma_vx\gamma_w^{-1}$. Let $J$ bound the lengths of these loops
and let $K$ be a common fellow-traveller constant for the comparisons
above. Normalize after each letter of the loop. The triangle
inequality at each common time gives the $JK$-fellow-traveller
property for every generator. Finally, reduced graph-of-groups
paths project to geodesics in the Bass--Serre tree, and all raw words
and padding stay in their vertex groups.
\end{proof}

\section{Returning to the original group}\label{sec:powersproof}

\begin{lemma}\label{lem:subgroup}
Suppose $G\le\widehat G$ comes from an inclusion of finite graphs
of groups over the same graph. Assume that the induced map of
Bass--Serre trees is an embedding and every vertex group of $G$ has finite index in the
corresponding vertex group of $\widehat G$. If $\widehat G$ has
the language of Proposition~\ref{prop:exposed}, then $G$ is automatic.
\end{lemma}
\begin{proof}
Let $\widehat L$ be the ambient automatic language and let
$H_v\le A_v$ denote the vertex inclusions.
The embedded original Bass--Serre tree is a convex $G$-invariant
subtree. The ambient normal form of $g\in G$ follows a tree
geodesic with both endpoints in this subtree, so it remains in it.
Every prefix $p$
of vertex type $v$ therefore satisfies $pA_v=g_vA_v$ for some
$g_v\in G$, including prefixes inside vertex words. Choose finite right transversals
for $H_v$ in $A_v$. Their union $R$ gives $p\in GR$, hence
$d(p,G)\le\max_{r\in R}d(1,r)$ in the ambient Cayley graph.
Thus $G$ is $\widehat L$-quasiconvex and is automatic by the rational
subgroup theorem of Gersten--Short
\cite{GerstenShort}\cite[thms~8.3.1 and 8.3.4]{WP}.
\end{proof}

\begin{proof}[Proof of Theorem~\ref{thm:norms}]
Choose weights $n_e$ as in Proposition~\ref{prop:equiv} and a positive
integer $D$ divisible by every $n_e$. At each vertex let
$$
 A_v=H_v\oplus C_D,\qquad C_D=\Z/D\Z,
 \qquad E_e=(n_ea_e,n_e).
$$
These attachments define an ambient graph of groups
$\widehat\Gamma$ satisfying Proposition~\ref{prop:exposed}.
Keep the edge traversals fixed, map $h\in H_v$ to $(Dh,0)$, and map
each original edge generator to the $(D/n_e)$th power of its ambient
counterpart. These maps agree on attachments since
$(D/n_e)E_e=(Da_e,0)$.

Since $n_e\in C_D$ has order $D/n_e$,
\begin{equation}\label{eq:edge-intersection}
 (DH_v\oplus0)\cap\langle E_e\rangle
   =\langle(Da_e,0)\rangle.
\end{equation}
Thus a reduced original
word remains reduced in the ambient group. The group map is injective,
and the induced tree map is locally injective on incident-edge cosets,
hence is an embedding. The image of each vertex group has finite
index in its ambient vertex group, so Lemma~\ref{lem:subgroup}
proves automaticity.
\end{proof}

\section{The rank-two criterion}\label{sec:equitable}

Assume henceforth that every vertex group is $\Z^2$.

For $x,s\in H_v$, let
$$
 I_v(x,s)=|\det(x,s)|.
$$
This is the geometric intersection number of the corresponding closed
curves on the vertex torus, counted with their covering multiplicities.
An \emph{equitable set} consists of finite families $S_v$ of nonzero
vectors in $H_v$, with repetitions allowed, indexed by the vertices,
such that each $S_v$ generates a finite-index subgroup of
$H_v$ and
\begin{equation}\label{eq:equitable}
 \sum_{s\in S_{o(e)}}I_{o(e)}(a_e,s)
 =\sum_{s\in S_{t(e)}}I_{t(e)}(a_{\bar e},s)
 \qquad\text{for every edge }e.
\end{equation}

An equitable set is \emph{fortified} if every incident attachment has
a parallel vector in $S_v$ \cite[\S2.1]{WoodhouseSpecial}.

An action is \emph{metrically proper} if
$\{g:d(x,gx)\le R\}$ is finite for every $R$, for one (hence every)
point $x$.

\begin{theorem}\label{thm:criteria}
For a tubular graph of groups, the following are equivalent:
\begin{enumerate}[label=\textup{(\roman*)}]
\item The vertex planes admit compatible strictly convex norms.
\item The power condition of Proposition~\ref{prop:equiv} holds.
\item There is a fortified equitable set.
\item The group admits a metrically proper action by cubical
automorphisms on a CAT(0) cube complex.
\end{enumerate}
\end{theorem}

\begin{proof}
Combine Propositions~\ref{prop:equiv}, \ref{prop:equitable}, and
\ref{cub:proper}.
\end{proof}

\begin{corollary}\label{cor:cubical-auto}
A tubular group with a metrically proper action on a CAT(0) cube
complex by cubical automorphisms is automatic.
\end{corollary}

\subsection{Intersection norms}

\begin{lemma}[Planar norm balls]\label{lem:zonotope}
Let $P\subset\R^2$ be a rational centrally symmetric polygon with centre
$0$ and nonempty interior. The norm
$N_P(x)=\inf\{t>0:x\in tP\}$ has the form
\begin{equation}\label{eq:intersection-norm}
 N_P(x)=\sum_{j=1}^m|\det(x,w_j)|,
 \qquad w_j\in\Q^2-\{0\},
\end{equation}
where the $w_j$ span $\R^2$. Their directions can be chosen to be
exactly the directions of the vertices of $P$, modulo sign.

More generally, for any spanning family of nonzero vectors $w_j$ and
the norm in \eqref{eq:intersection-norm}, a nonzero vector $a$ has
$a/N_P(a)$ at a vertex of its unit ball if and only if some $w_j$ is
parallel to $a$.
\end{lemma}

\begin{proof}
Work in the dual plane and let
$$
 Z=P^\circ=\{\ell:\ell(x)\le1\text{ for all }x\in P\}.
$$
Every centrally symmetric polygon centred at $0$ is a Minkowski sum
of centred line segments.
Let its successive oriented side vectors be
$$
 d_1,\ldots,d_m,-d_1,\ldots,-d_m.
$$
The Minkowski sum
$\sum_j[-d_j/2,d_j/2]$ has the same successive side vectors.
It is therefore a translate of the polygon, and their common centre
$0$ makes the translation zero. Applied to $Z$, this gives
$$
 Z=\sum_j[-\ell_j,\ell_j],\qquad \ell_j\in(\Q^2)^*.
$$
For each $j$ there is a unique rational vector $w_j$ such that
$\ell_j(x)=\det(x,w_j)$. Taking support functions gives
$$
 N_P(x)=\max_{\ell\in Z}\ell(x)=\sum_j|\ell_j(x)|.
$$
The $w_j$ span the plane, since otherwise this expression would vanish
on a nonzero vector. A side of $Z$ corresponds under polarity to a
vertex $u$ of $P$ and is parallel to the line $\{\ell:\ell(u)=0\}$.
Thus its half-side vector $\ell_j$ vanishes on $u$, and $w_j$ is
parallel to $u$.

For an arbitrary spanning family $w_j$, let
$\lambda_j(x)=\det(x,w_j)$ and
$Z=\sum_j[-\lambda_j,\lambda_j]$.
The given norm is the support function of $Z$, so its unit ball is
$Z^\circ$. After parallel summands are combined, the side directions
of $Z$ are precisely the directions of the $\lambda_j$.
Polarity therefore identifies the vertex directions of $Z^\circ$
with the lines $\ker\lambda_j=\R w_j$, proving the last assertion.
\end{proof}

\begin{proposition}\label{prop:equitable}
The power condition is equivalent to the existence of a fortified
equitable set. If at least two attachment slopes occur at a vertex,
the set may use exactly those slopes. If there is only one, one
arbitrary additional rational slope suffices.
\end{proposition}

\begin{proof}
Suppose first that the power condition holds. At a vertex with at
least two attachment slopes let
$$
 P_v=\conv\{\pm n_ea_e:o(e)=v\}.
$$
This is a rational centrally symmetric polygon with nonempty interior,
and every listed vector is a vertex. With just one attachment slope,
the distinct vectors are $\pm u$. Choose any rational vector $z$
independent of $u$ and let $P_v=\conv\{\pm u,\pm z\}$.
For an empty incident set choose a rational diamond. In all cases,
the norm satisfies
$$
 N_{P_v}(a_e)=\frac1{n_e}.
$$
Apply Lemma~\ref{lem:zonotope} at each vertex and choose a single
positive integer $D$ clearing the denominators of all the resulting
vectors $w_{vj}$. Let
$$
 S_v=\{Dw_{vj}:1\le j\le m_v\}.
$$
These vectors span the plane, so they generate a finite-index subgroup
of $H_v$. Moreover,
$$
 \sum_{s\in S_v}I_v(a_e,s)
 =D N_{P_v}(a_e)=\frac D{n_e}.
$$
The two ends agree because $n_e=n_{\bar e}$. Thus the family is
equitable. The assertion about its directions follows from the lemma.

Conversely, let $(S_v)$ be an equitable set containing every attachment
slope. Its intersection functions
$$
 N_v(x)=\sum_{s\in S_v}|\det(x,s)|
$$
are norms, since each $S_v$ spans the plane. Let
$L_e=N_{o(e)}(a_e)=N_{t(e)}(a_{\bar e})$.
These are positive integers. By the last assertion of
Lemma~\ref{lem:zonotope}, every normalized attachment $a_e/L_e$
is a vertex of the corresponding unit ball. Choose a common positive
multiple $L$ of the $L_e$ and let $n_e=L/L_e$.
Then all the distinct signed vectors $\pm n_ea_e$ are vertices of
the scaled unit ball, hence also of their own convex hull.
This is the power condition.

\end{proof}

\subsection{A linear decision criterion}

\begin{corollary}\label{cor:decidable}
The conditions of Theorem~\ref{thm:criteria} are decidable from the
attachment vectors of the given graph of groups.
\end{corollary}

\begin{proof}
At each vertex choose primitive representatives
$p_{v1},\ldots,p_{vk_v}$ of all attachment slopes, modulo sign.
If there is only one slope, adjoin any primitive transverse vector.
With no attachments, choose a basis. Proposition~\ref{prop:equitable}
reduces the criterion to
\begin{equation}\label{eq:positive-system}
 \sum_j c_{o(e),j}|\det(a_e,p_{o(e),j})|
 =\sum_j c_{t(e),j}|\det(a_{\bar e},p_{t(e),j})|,
 \qquad c_{vj}>0.
\end{equation}
The forward construction gives positive rational coefficients.
Conversely, a positive real solution can be approximated within the
rational nullspace by a positive rational solution. Clearing a common
denominator gives positive integers $m_{vj}$. The vectors
$m_{vj}p_{vj}$ form a fortified equitable set.

Write the system as $Ac=0$, $c>0$. By homogeneity it is equivalent
to $Ac=0$, $c\ge\mathbf1$, a rational linear feasibility problem.
\end{proof}

For $W$, let $\alpha,\beta,\gamma>0$ be the coefficients of the
vectors $a,b,a+b$. The system \eqref{eq:positive-system}
becomes
$$
 \beta+\gamma=2(\alpha+\beta),\qquad
 \alpha+\gamma=2(\alpha+\beta).
$$
Its positive solutions are
$(\alpha,\beta,\gamma)=t(1,1,3)$, with $t>0$.
Taking $t=1$ gives the fortified equitable set
$S=\{a,b,3(a+b)\}$.

\section{Proper cubical actions}\label{sec:cubical}

Let $X$ be the standard graph of tori and cylinders for $\Gamma$. Its
universal cover $\widetilde X$ is a tree of vertex planes joined by
geometric edge strips. An equitable set supplies horizontal walls whose nonempty
traces in vertex planes are single lines in the prescribed directions,
together with vertical walls across the edge strips
\cite[\S3]{WiseCubular}\cite[\S2.2]{WoodhouseSpecial}.
Horizontal walls project to subtrees of the Bass--Serre
tree. A point off the walls determines a canonical dual vertex by
choosing the side of each wall containing it. The distance between
two such vertices is the number of separating walls.

\begin{proposition}\label{cub:proper}
The group $G$ admits a metrically proper action on a CAT(0) cube
complex by cubical automorphisms if and only if it admits a fortified
equitable set. Moreover, for any wall system obtained from a finite
equitable set by the standard construction, the dual action is
metrically proper if and only if the equitable set is fortified.
\end{proposition}

\subsection{Periodic planes and intersection norms}

All cubes have unit side lengths, including after subdivision.
Metric properness is the same for the combinatorial metric $d_1$
and the CAT(0) metric $d_2$, since for vertices $p,q$,
\begin{equation}\label{cub:metrics}
 \sqrt{d_1(p,q)}\le d_2(p,q)\le d_1(p,q).
\end{equation}
For the lower bound, use the finitely many separating hyperplane
coordinates to map to Euclidean space. This map is $1$-Lipschitz
on each cube, hence for the length metric, and its endpoint difference
has length $\sqrt{d_1(p,q)}$.

Suppose $A\cong\Z^2$ acts metrically properly on a CAT(0) cube
complex $Y$. Subdivide to remove inversions. Woodhouse's theorem
\cite[thm~4.3]{WoodhouseAxis} gives an $A$-invariant finite-dimensional
CAT(0) subcomplex $Z\subset Y$, combinatorially isometrically embedded.
Every hyperplane of
$Z$ has a rank-one stabilizer in $A$. The proof of
\cite[cor~4.4]{WoodhouseAxis} gives an $A$-invariant Euclidean plane
$E\subset Z$ on which $A$ acts cocompactly. The Euclidean metric on
$E$ is induced by the intrinsic metric of $Z$.

An ambient hyperplane meeting $Z$ restricts to a single hyperplane
of $Z$, since a combinatorial geodesic in $Z$ cannot cross an ambient
hyperplane twice. No hyperplane contains $E$. Otherwise all its
$A$-translates would contain $E$. Only finitely many hyperplanes
pass through a point, so its stabilizer would have rank two.

At a point of a hyperplane trace, a small disk in $E$ lies in the
product carrier of the hyperplane of $Z$. The normal coordinate is
affine on this disk, since geodesics in the carrier have affine normal
coordinates. The trace is closed and convex. If it had nonempty
interior, local affinity would make its interior closed in $E$,
forcing the hyperplane to contain $E$. Thus the normal coordinate
is nonconstant on every such disk, and the trace is locally a
straight line. Being closed and convex, it is a complete line. The normal
coordinate changes sign across this line, so its complementary
halfplanes lie on opposite sides of the hyperplane.
The action on $E$ is by lattice translations, since commutativity
and cocompactness make every Euclidean displacement function bounded.

\begin{lemma}[Intersection norms from periodic planes]\label{cub:norm}
Let $A\cong\Z^2$ act metrically properly on $Y$, and let $E$ be a periodic plane
with the properties above. There is a finite spanning family $S$ of
nonzero vectors in $A$, with repetitions allowed, such that
$$
 \tau_1(a):=\lim_{n\to\infty}\frac{d_1(z,a^nz)}n
   =\sum_{s\in S}|\det(a,s)|\qquad(a\in A).
$$
Here $z$ is any vertex of $Y$, and $\tau_1(a)$ is the \emph{stable
translation length} in the combinatorial metric.
The directions of $S$ are exactly the hyperplane trace directions in
$E$. Consequently the right-hand side extends to a norm on
$A\otimes\R$.
\end{lemma}

\begin{proof}
A point of a cube $Q$ lies at distance at least $1/2$ from every
hyperplane missing $Q$, as its cubical coordinate shows. Hence
compact sets meet finitely many hyperplanes. A fundamental
parallelogram in $E$ therefore gives finitely many $A$-orbits of
hyperplanes meeting $E$. Choose representatives $H_1,\ldots,H_t$.

An irrational trace direction would give densely spaced
$A$-translates, contradicting finiteness on a compact transverse
segment. Let $p_i$ be primitive in the direction of $H_i\cap E$.
The stabilizer of $H_i$ lies in $\langle p_i\rangle$, while the
translates $p_i^nH_i$ contain the same line and are therefore
finite in number. Thus
$$
 \operatorname{Stab}_A(H_i)=\langle m_ip_i\rangle
 \qquad(m_i\ge1).
$$
Let $s_i=m_ip_i$, one vector for each hyperplane orbit.

Choose $x\in E$ outside all hyperplanes and identify $E$ with
$A\otimes\R$, with $x$ as origin. Rounding the coordinates of a
cube containing $x$ gives a vertex $z$ on the same side as $x$
of every hyperplane. Let $\ell_i(u)=\det(u,p_i)$. The traces in
the $i$th orbit have equations
$$
 \ell_i(u)=\alpha_i+j
 \qquad(j\in\Z,\ \alpha_i\notin\Z).
$$
Each line is the trace of exactly
$[\langle p_i\rangle:\langle m_ip_i\rangle]=m_i$ distinct
hyperplanes in this orbit. The same hyperplanes separate $x,ax$ and $z,az$,
and those missing $E$ separate neither pair. Counting levels gives
$$
 d_1(z,az)=\sum_i m_i|\ell_i(a)|
          =\sum_i|\det(a,s_i)|.
$$
Replacing $a$ by $na$ proves the stable-length formula. Changing
the basepoint changes displacement by a bounded amount.
Finally, if the $s_i$ did not span, a nonzero lattice vector
parallel to all of them would fix $z$, contrary to metric properness.
\end{proof}

\subsection{Missing attachment slopes}

\begin{lemma}[Missing slopes]\label{cub:missing}
Let $D=A*_{\langle c\rangle}B$, where $A,B\cong\Z^2$ and $c\ne1$.
Suppose $D$ acts cubically on $Y$, the restriction to $A$ is metrically
proper, and $E$ is an $A$-periodic plane as above. If
no hyperplane trace in $E$ is parallel to $c$, the action is not
metrically proper.
\end{lemma}

\begin{proof}
The element $c$ is central in $D$. Choose $x\in E$ outside the
hyperplanes and a cube vertex $z$ with the same orientations, as in
Lemma~\ref{cub:norm}. Let $\mathcal H$ be the hyperplanes meeting
$E$, and let $\mathcal K$ be the complementary family. Every member
of $\mathcal H$ separates the positive and negative tails of the
$c$-orbit of $z$: all $c^nz$ for sufficiently large positive $n$
lie on one side, and all $c^{-n}z$ on the other. No member of
$\mathcal K$ has this property.

This tail description is independent of the basepoint. If a
hyperplane has infinite $\langle c\rangle$-orbit, only finitely many
of its translates separate two fixed vertices, so the sides
containing their $c$-orbit tails eventually agree in each direction.
If a hyperplane has finite $\langle c\rangle$-orbit, some positive
power of $c$ preserves each of its halfspaces. Its side sequence is
therefore periodic and cannot separate opposite tails. Since $D$
centralizes $c$, it preserves $\mathcal H$ with each hyperplane equipped with the
choice of side containing the positive $c$-tail.

Every orbit of hyperplanes under $\langle c\rangle$ in $\mathcal H$
contains exactly one hyperplane
separating $x$ from $cx$, since its trace moves transversely under
$c$. Hence there are finitely many such orbits, all infinite.
Pass to the finite-index subgroup $D_0\le D$ preserving each of
these finitely many orbits. Choose representatives $H_1,\ldots,H_r$,
oriented toward the positive $c$-tail. Centrality of $c$ gives a
homomorphism
$$
 \chi:D_0\longrightarrow\Z^r,\qquad
 g(c^nH_i)=c^{n+\chi_i(g)}H_i.
$$
Thus $D_0$ has abelian image on the oriented hyperplanes of
$\mathcal H$.

Choose $b\in A\cap D_0$ and $k\in B\cap D_0$ independent of $c$ in
their respective vertex groups. By the amalgam normal-form theorem,
$$
 g_n=b^nkb^{-n}\qquad(n\ge0)
$$
are pairwise distinct. They all induce the same action as $k$ on
the oriented hyperplanes in $\mathcal H$.

Let $d_{\mathcal H}$ and $d_{\mathcal K}$ count separating
hyperplanes in the two families. These are $D$-invariant pseudometrics
and $d_1=d_{\mathcal H}+d_{\mathcal K}$. Since $g_n$ and $k$ act
identically on the oriented hyperplanes of $\mathcal H$,
$d_{\mathcal H}(z,g_nz)=d_{\mathcal H}(z,kz)$.
Every hyperplane of $\mathcal K$ puts $E$ on one side, and $b$
preserves $E$. Thus $d_{\mathcal K}(z,b^{-n}z)=0$.
Invariance and the triangle inequality give
$$
 d_{\mathcal K}(z,g_nz)
 =d_{\mathcal K}(b^{-n}z,kb^{-n}z)
 =d_{\mathcal K}(z,kz).
$$
Thus $d_1(z,g_nz)=d_1(z,kz)$ for every $n$, contradicting metric
properness.
\end{proof}

\subsection{Fortification and metric properness}

\begin{proof}[Proof of Proposition~\ref{cub:proper}]
Suppose first that the equitable set is fortified. In the tubular
universal cover $\widetilde X$, choose a point $x$ in a vertex plane,
outside the walls. Let $d_{\mathcal W}$ count separating
walls. We show that only finitely many $g$ satisfy
$d_{\mathcal W}(x,gx)\le R$.

Vertical walls bound the length of the Bass--Serre path by $R$.
Fix the type of the first edge, meaning its oriented edge in the
finite quotient $\Gamma$, and let $L$ be the attaching line of a
possible lift in the current vertex plane.
Fortification supplies a periodic family of horizontal walls with
traces parallel to $L$. Any such wall separating $x$ from $L$
also separates $x$ from $gx$: it misses the edge strip, so its
projected subtree misses the component beyond that edge.
Thus $L$ has only finitely many possible transverse positions.
Only finitely many lifts of the chosen edge have attaching line $L$.

For each possible first edge choose a fixed point $x_e$ outside the
walls in the next plane. The triangle inequality gives
$$
 d_{\mathcal W}(x_e,gx)\le R+d_{\mathcal W}(x_e,x).
$$
Repeating the argument gives finitely many extensions of each fixed
prefix. The depth is at most $\lfloor R\rfloor$, so only finitely many
terminal planes occur. In each, two independent periodic families
of wall lines confine $gx$ to a bounded region. Since these points
lie in a lattice orbit and the deck action is free, only finitely
many $g$ occur. Wall counts equal combinatorial distances between
the canonical dual vertices, proving metric properness.

Conversely, suppose $G$ acts metrically properly on a CAT(0) cube
complex $Y$. Subdivide to remove inversions if necessary. Apply Lemma~\ref{cub:norm} to
Woodhouse's periodic plane for each $H_v$, obtaining a finite
spanning family $S_v$. Stable length is conjugacy-invariant,
and the edge images are conjugate in $G$. Hence
$$
 \sum_{s\in S_{o(e)}}|\det(a_e,s)|
 =\tau_1(a_e)=\tau_1(a_{\bar e})
 =\sum_{s\in S_{t(e)}}|\det(a_{\bar e},s)|.
$$
Thus $(S_v)$ is equitable. For two adjacent Bass--Serre vertices
$\widetilde v,\widetilde w$, with stabilizers
$H_{\widetilde v},H_{\widetilde w}$ and edge stabilizer $\langle c\rangle$,
the normal-form theorem embeds
$H_{\widetilde v}*_{\langle c\rangle}H_{\widetilde w}$ in $G$.
Lemma~\ref{cub:missing} therefore forces every attachment direction
to occur among the traces in each vertex plane. The $S_v$ are
fortified.

Finally, suppose a wall system $\mathcal W$ is obtained from an
equitable set that is not fortified. Choose adjacent vertex planes
with stabilizers $A,B$ and edge stabilizer $\langle c\rangle$, so that
no trace in the $A$-plane $E$ is parallel to $c$, and let
$D=A*_{\langle c\rangle}B\le G$. Choose $x\in E$ off the walls.
The nonempty traces form a locally finite, $A$-periodic family of
lines. Only finitely many walls separate two fixed points off the
walls, and each wall missing $E$ places all of $E$ on one side.
The tail argument of Lemma~\ref{cub:missing} therefore gives a
finite-index subgroup $D_0\le D$ with abelian action on the walls
meeting $E$, oriented toward the positive $c$-tail.
Choose $b\in A\cap D_0$ and $k\in B\cap D_0$ independent of $c$
in their respective vertex groups. The same normal-form and
pseudometric arguments give pairwise distinct elements
$g_n=b^nkb^{-n}$ satisfying
$$
 d_{\mathcal W}(x,g_nx)=d_{\mathcal W}(x,kx)
 \qquad(n\ge0),
$$
where $d_{\mathcal W}$ counts separating walls. These counts equal
distances between the canonical dual vertices, so the dual action
is not metrically proper.
\end{proof}

\section{Further examples}\label{sec:examples}

\paragraph{A proper cubulation of $W$.}
The fortified equitable set $S=\{a,b,3(a+b)\}$ gives a metrically
proper cubical action of $W$, which is free since $W$ is torsion-free.
Since $W$ is finitely generated and non-Hopfian, it is not residually
finite and hence not virtually special. Woodhouse's characterization
\cite[thm~1.1]{WoodhouseSpecial} therefore implies that this cube
complex is neither locally finite nor finite-dimensional.

\subsection{Automatic groups that are not CAT(0)}

Let
$$
 K=\left\langle a,b,s,t,u\ \middle|\
 \begin{array}{l}
 [a,b]=1,\quad s^{-1}a^3s=b^3,\\
 t^{-1}a^3t=(ab)^2,\quad
 u^{-1}a^3u=(ab^{-1})^2
 \end{array}\right\rangle.
$$
The distinct signed attachment vectors are the vertices of an octagon,
with representatives
$$
 (3,0),\qquad(0,3),\qquad(2,2),\qquad(2,-2).
$$
They are strictly exposed by
$$
 \frac{x}{3},\qquad\frac{y}{3},\qquad
 \frac{x+y}{4},\qquad\frac{x-y}{4},
$$
respectively. Thus $K$ is automatic. The set $\{2a,2b,a+b,a-b\}$
is fortified and equitable: its total intersection number with each
attachment is $12$.

The group is not $\CAT$. Such an action would give a Euclidean
quadratic form $Q$ taking equal values on the attachments. The
$s$-relation gives $Q(a)=Q(b)=r>0$. The parallelogram law then gives
$$
 Q(2a+2b)+Q(2a-2b)=16r,
$$
whereas the other two relations require the sum to be $18r$.

\subsection{The Brady--Bridson groups}

For positive integers $p,q$, consider
$$
 B_{p,q}=\langle a,b,s,t\mid [a,b]=1,\
 s^{-1}a^qs=a^pb,\ t^{-1}a^qt=a^pb^{-1}\rangle.
$$
The attachment vectors are $qa$ and $pa\pm b$. A compatible
strictly convex norm would give
$$
 pN(a)=N(pa)
 <\frac{N(pa+b)+N(pa-b)}2=qN(a),
$$
so $p<q$. Conversely, if $p<q$, the positive definite form
$$
 Q(xa+yb)=x^2+(q^2-p^2)y^2
$$
takes the value $q^2$ on all three attachment vectors. A flat torus
with this metric and Euclidean annuli of circumference $q$ give a
$\CAT$ realization: its universal cover is a tree of Euclidean planes
and strips glued along lines. Thus $B_{p,q}$ is $\CAT$ and automatic.

For $p\ge q$, Brady and Bridson \cite{BradyBridson} compute
$$
 \delta_{B_{p,q}}(n)\simeq n^{2\log_2(2p/q)}.
$$
For $p>q$ this is superquadratic, so $B_{p,q}$ is not automatic
\cite[thm~2.3.12]{WP}. At $p=q$ the Dehn function is quadratic,
but $qa$ is the midpoint of $pa+b$ and $pa-b$. Our criterion does
not decide automaticity.

\begin{corollary}\label{cor:one-relator}
For every odd integer $q\ge3$, the one-relator group
$$
 R_q=\left\langle x,t\ \middle|\
 x^2=\bigl(x^{-1}t^{-1}x^{2q}t\bigr)^2\right\rangle
$$
is automatic and non-Hopfian.
\end{corollary}
\begin{proof}
Introducing $y=x^{-1}t^{-1}x^{2q}t$ gives
$$
 R_q=\langle x,y,t\mid x^2=y^2,\ t^{-1}x^{2q}t=xy\rangle.
$$
Gardam--Woodhouse \cite[thm~B]{GardamWoodhouse} identify $B_{1,q}$
with an index-two subgroup of $R_q$. Since $1<q$, $B_{1,q}$ is
automatic, and hence so is $R_q$ \cite{WP}.

Following Button \cite[thm~4]{Button} and
Gardam--Woodhouse \cite[rem~3]{GardamWoodhouse}, we verify
non-Hopficity explicitly. Let $b=x^{-1}y$. Then
$$
 R_q=\langle x,b,t\mid x^{-1}bx=b^{-1},\
 t^{-1}x^{2q}t=x^2b\rangle.
$$
Since $q$ is odd and $x^2$ commutes with $b$, the assignments
$$
 \phi(x)=x^q,\qquad \phi(b)=b^q,\qquad \phi(t)=t
$$
define an endomorphism. Its image contains
$c=t^{-1}(x^q)^2t=x^2b$ and
$x^qcx^{-q}=x^2b^{-1}$, hence $x^4$.
Since $\gcd(q,4)=1$, the image contains $x$ and $b=x^{-2}c$, so
$\phi$ is surjective. The word $[t^{-1}x^2t,b]$ is nontrivial
by Britton's lemma: $x^2\notin\langle x^{2q}\rangle$ and
$b\notin\langle x^2b\rangle$ in the Klein bottle vertex group.
Its image is $[x^2b,b^q]=1$, so $\phi$ is not injective.
\end{proof}

\subsection{Gersten's configuration}\label{ex:gersten}

The group $B_{1,1}$ is Gersten's group
\cite{Gersten}\cite[ex~1.4]{WiseCubular}. It has an equitable set
but no fortified equitable set.

\begin{figure}[htbp]
\centering
\begin{tikzpicture}[scale=2.2,>=stealth]
 \fill[gray!8] (-.5,-.5) rectangle (.5,.5);
 \draw[->,gray] (-.76,0)--(.82,0) node[right] {$a$};
 \draw[->,gray] (0,-.68)--(0,.82) node[above] {$b$};
 \draw[thick] (-.5,-.5) rectangle (.5,.5);
 \draw[very thick,blue!65!black] (-.5,.5)--(.5,.5);
 \fill (-.5,.5) circle (.022) node[above left] {$\frac{b-a}{2}$};
 \fill (.5,.5) circle (.022) node[above right] {$\frac{a+b}{2}$};
 \fill[blue!65!black] (0,.5) circle (.027) node[below right] {$\frac b2$};
\end{tikzpicture}
\caption{Gersten's equitable norm ball. The normalized middle
attachment lies inside a side, and its direction cannot be fortified.}
\label{fig:gersten-polar}
\end{figure}
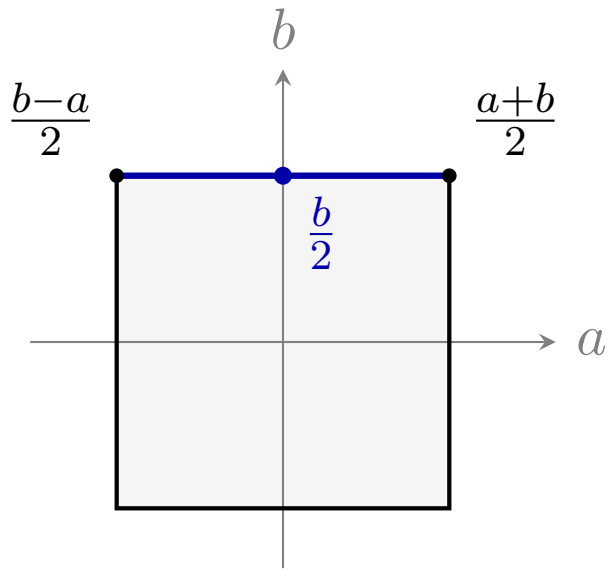

Interchanging $a,b$ and using
additive notation gives the attachments
$$
 b\longleftrightarrow a+b,\qquad
 b\longleftrightarrow b-a.
$$
The family $S=\{a+b,a-b\}$ generates an index-two subgroup of $\Z^2$
and is equitable: the total intersection number with each attachment
is $2$. Its norm and unit ball are
$$
 N(x,y)=|x-y|+|x+y|=2\max\{|x|,|y|\},\qquad
 P=[-\tfrac12,\tfrac12]^2.
$$
The normalized vectors $(a+b)/2$ and $(b-a)/2$ are the two upper
corners, whereas $b/2$ is the midpoint of the upper side.
The missing curve direction is $b$, as shown in Figure~\ref{fig:gersten-polar}.

Every equitable set omits the direction $b$. Indeed, for every
vector $s$, the triangle inequality gives
$$
 I(a+b,s)+I(b-a,s)-2I(b,s)\ge0.
$$
If $s=kb$ with $k\ne0$, the difference is $2|k|>0$.
But equitability makes the sum of these differences zero.
Thus the equitable set gives a free cubical action
\cite[thm~1.1]{WiseCubular}, while Proposition~\ref{cub:proper}
excludes a metrically proper cubical action.

\FloatBarrier
\section*{Tool Use}
We first discovered automaticity of $W$ using KBMAG \cite{KBMAG}
in October 2026. We subsequently developed the proof and
generalization presented here.
We used LLMs to explore examples and proof strategies,
check arguments and references, and revise the exposition.

\end{document}